\documentclass{article}
\usepackage[a4paper, margin=1in]{geometry}
\usepackage{setspace}
\usepackage{xcolor}
\usepackage{soul}
\usepackage{graphicx}
\usepackage{amsmath, amsthm, amssymb}
\usepackage{mathtools}
\usepackage{hyperref} 
\usepackage{enumerate}
\newtheorem{theorem}{Theorem}[section]
\newtheorem{lemma}[theorem]{Lemma}
\newtheorem{corollary}[theorem]{Corollary}
\theoremstyle{definition}

\newtheorem{example}[theorem]{Example}
\newtheorem{remark}[theorem]{Remark}
\newcommand{\one}{\mathbf{1}}
\DeclareMathOperator{\adj}{adj}

\DeclareMathOperator{\In}{In}
\usepackage{float}
\usepackage{booktabs}
\title{ Determinant, Singularity, Inertia and
Moore–Penrose Inverse of the Hamming Matrix
of a Graph}
\usepackage{authblk}
\author[1,\footnote{riddhi@tezu.ernet.in}]{Amitariddhi Sinha}
\author[2,\footnote{som@tezu.ernet.in}]{Somnath Paul}
\affil[1,2]{Department of Applied Sciences, Tezpur University, Assam, India}
\date{}

\begin{document}

\maketitle

\begin{abstract}
 \noindent
 The Hamming matrix of a graph records the Hamming distances between the rows of its vertex--edge incidence matrix. Writing it as a low-rank modification of the signless Laplacian, we obtain its determinant for every graph. For connected bipartite graphs the determinant is expressed through the number of edges, the number of spanning trees and the difference of the two part sizes, which gives a Hamming analogue of the Graham--Pollak theorem for trees. For every graph we determine the nullity and inertia of the Hamming matrix in terms of its bipartite components; in particular, for a connected graph on at least two vertices it is singular exactly when the graph is balanced bipartite. We give the Moore--Penrose inverse (the inverse, when it exists) of the Hamming matrix of every graph by two explicit formulas in terms of the Moore--Penrose inverse of the signless Laplacian, and express them through the distance matrix for trees.
 \\[2mm]
 \end{abstract}

\baselineskip=0.20in

\section{Introduction}

Let $G$ be a simple graph with vertices $v_1,\dots, v_n$, $m$ edges, and unsigned vertex--edge incidence matrix $B\in\{0,1\}^{n\times m}$. Each row $b_i$ of $B$ is a binary string of length $m$. The \emph{Hamming matrix} $H(G)=[h_{ij}]$ is the $n\times n$ matrix whose $(i,j)$-entry is the Hamming distance between $b_i$ and $b_j$. It was introduced by Vu\v{c}i\'cevi\'c, Red\v{z}epovi\'c and Stojanovi\'c~\cite{VRS25}, together with the Hamming energy $HE(G)$, the sum of the absolute values of the eigenvalues of $H(G)$, which turns out to discriminate well between isomers~\cite{RVS24}. Since then, the Hamming spectrum has been studied for complete bipartite and regular graphs~\cite{RSC25}. Bounds for paths and closed forms for regular graphs, their complements and line graphs are given in~\cite{BSV26a}, and equitable partitions give closed forms for semi-regular bipartite, complete multipartite, wheel and windmill graphs~\cite{BSV26b}. Ramane, Mellikeri, Patil and Parvathalu~\cite{RMPP26} proved that $H(G)$ has exactly one positive eigenvalue for $G\notin\{K_2,\overline{K_n}\}$ and deduced the sign of $\det H(G)$. Tang and Li~\cite{TL26} determined the graphs maximising the Hamming spectral radius among connected graphs with exactly one or exactly two vertices of degree greater than~$2$.

All of this work concerns eigenvalues and energy. The classical questions asked of any graph matrix (determinant, singularity, inverse) have not been addressed for $H(G)$. For the distance matrix they form one of the best-known lines of the subject. Graham and Pollak~\cite{GP71} proved $\det D(T)=(-1)^{n-1}(n-1)2^{n-2}$ for every tree $T$, independent of its structure. Graham and Lov\'asz~\cite{GL78} showed that $D(T)^{-1}$ is $-\frac{1}{2}$ the Laplacian plus a rank-one matrix; see~\cite{Bap14} for the many subsequent extensions. The purpose of this paper is to answer the corresponding questions for $H(G)$.

Our starting point is the identity
\[
H(G)=d\one^T+\one d^T-2Q
\]
(Lemma~\ref{lem:H}), where $d$ is the degree vector and $Q=BB^T$ the signless Laplacian. Since $h_{ij}=\|b_i-b_j\|^2$, $H(G)$ is a Euclidean distance matrix (EDM) with Gram matrix $Q$. General formulas for the inverse and Moore--Penrose inverse of an EDM are known~\cite{BB07,KB16}. They are written in terms of the \emph{centred} Gram matrix $-\frac{1}{2}PHP$ with $P=I-\frac{1}{n}J$, which for $H(G)$ is not a standard graph matrix. Here we work with $Q$ itself. This makes the combinatorics visible: the bipartition, the number of spanning trees, and for trees the distance matrix.

\section{Preliminaries}

\paragraph{Notation.}
Throughout, $d=(d_1,\dots, d_n)^T$ is the degree vector, $\mathrm{Deg}=\mathrm{diag}(d)$, $A$ the adjacency matrix, $Q=\mathrm{Deg}+A$ the signless Laplacian~\cite{CRS07}, and $L=\mathrm{Deg}-A$ the Laplacian. We write $\one$ for the all-ones vector, $J=\one\one^T$, $P=I-\frac{1}{n}J$, and $\tau(G)$ for the number of spanning trees. For a square matrix $M$, $\adj(M)$ is its adjugate, so $M\adj(M)=\det(M)I$. The \emph{Moore--Penrose inverse} $M^{\dagger}$ is the unique matrix $X$ satisfying 
\[
MXM=M, \qquad XMX=X,\qquad (MX)^T=MX,\qquad (XM)^T=XM;
\]
see~\cite{BIG03}. If $M$ is invertible, then $M^{\dagger}=M^{-1}$. If $M$ is symmetric, then $M^{\dagger}$ is symmetric, $\ker M^{\dagger}=\ker M$, and $MM^{\dagger}=M^{\dagger}M$ is the orthogonal projection onto $(\ker M)^{\perp}$. If $S$ is orthogonal, then $(SMS^T)^{\dagger}=SM^{\dagger}S^T$. The inertia $\In (M)=(n_+,n_-,n_0)$ counts the positive, negative and zero eigenvalues of a symmetric matrix $M$.

\paragraph{Bipartite components.}
Graphs need not be connected. A connected component $C$ of $G$ is a \emph{bipartite component} if it has no odd cycle; an isolated vertex is a bipartite component. For such $C$ with bipartition $(X_C, Y_C)$ (for an isolated vertex $v$, $X_C=\{v\}$, $Y_C=\emptyset$), let $z_C\in\mathbb R^n$ be its \emph{signature vector}: $1$ on $X_C$, $-1$ on $Y_C$ and $0$ elsewhere. Put $n_C=|C|=z_C^Tz_C$ and $k_C=|X_C|-|Y_C|=\one^Tz_C$, and call $C$ \emph{balanced} if $k_C=0$. An isolated vertex is never balanced. Let $b=b(G)$ be the number of bipartite components, and put 
\[
\hat z=\sum_{C}\frac{k_C}{n_C}\, z_C,\qquad \kappa=\sum_C\frac{k_C^2}{n_C},
\]
the sums running over the bipartite components. When $G$ itself is connected and bipartite we write simply $z$, $S=\mathrm{diag}(z)$ and $k=|X|-|Y|$.

The entrywise formula $h_{ij}=d_i+d_j-2a_{ij}$ for the Hamming distance between rows of $B$ is due to Ramane et al.~\cite{RBJ22}. Written in matrix form, it is the classical relation between a Euclidean distance matrix and its Gram matrix~\cite{Sch35, Gow85}, here $h_{ij}=\|b_i-b_j\|^2=q_{ii}+q_{jj}-2q_{ij}$ with $Q=BB^T$.

\begin{lemma}[\cite{RBJ22}]\label{lem:H}
  For every graph $G$, $H(G)=d\one^T+\one d^T-2Q$. In particular, $H(G)$ is a Euclidean distance matrix with Gram matrix $Q$, and $H(G)\one=(n-4)d+2m\one$.  
\end{lemma}

The last identity follows from $Q\one=2d$ and $\one^Td=2m$.

\begin{lemma}[\cite{CRS07}]\label{lem:Q}
    For every graph $G$, $Q$ is positive semidefinite and $\ker Q=\mathrm{span}\{z_C: C\text{ a bipartite component}\}$. If $G$ is connected and bipartite, then $SQS=L$.
\end{lemma}

We use the following immediate consequences of Lemma~\ref{lem:Q} and of the standard properties of $M^{\dagger}$ recalled above~\cite{BIG03}. The vectors $z_C$ have disjoint supports, so $\dim\ker Q=b$ and 
\[
\Pi:=QQ^{\dagger}=I-\sum_C\frac{z_Cz_C^T}{n_C},\qquad \Pi\one=\one-\hat z .
\]
Thus $\hat z$ is the orthogonal projection of $\one$ onto $\ker Q$, and $\one^T\hat z=\hat z^T\hat z=\kappa$. In particular, $\one\perp\ker Q$ (equivalently $\one\in\mathrm{range}\,Q$) if and only if every bipartite component is balanced; this excludes isolated vertices. Every edge of a bipartite component $C$ joins $X_C$ to $Y_C$, so $d^Tz_C=0$. If $G$ is connected and bipartite, then $Q^{\dagger}=SL^{\dagger}S$ because $S$ is orthogonal~\cite{BIG03}.

We also need the adjugate of $Q$. Recall two standard facts~\cite{HJ13}: a matrix of rank at most $n-2$ has zero adjugate, and a symmetric matrix $M$ of rank $n-1$ whose kernel is spanned by a unit vector $u$ satisfies $\adj(M)=p\,uu^T$, where $p$ is the product of the nonzero eigenvalues of $M$. The second fact follows from the identity $\adj(M)=\displaystyle\sum_i\bigl(\prod_{j\neq i}\lambda_j\bigr)u_iu_i^T$, valid for any spectral decomposition $M=\displaystyle\sum_i\lambda_iu_iu_i^T$, since only the term belonging to the zero eigenvalue survives. Now $Q$ is the direct sum of the signless Laplacians $Q(C)$ of the components $C$ of $G$. If $C$ is non-bipartite, then $Q(C)$ is positive definite and the product of its eigenvalues is $\det Q(C)$. If $C$ is bipartite, then $Q(C)$ is similar to the Laplacian $L(C)$ (Lemma~\ref{lem:Q}), and by the matrix-tree theorem~\cite{Bap14},~\cite{CDS95} the product of its nonzero eigenvalues is $n_C\,\tau(C)$. Since $\dim\ker Q=b$ and $\ker Q$ is spanned by the unit vectors $z_C/\sqrt{n_C}$, we obtain 
\begin{equation}\label{eq:adjQ}
    \adj(Q)=\begin{cases}
        0 & \text{ if } b\ge2, \\
        \tau(C)\displaystyle\prod_{C'\neq C}\det Q(C')\;z_Cz_C^T & \text{ if } b=1,
    \end{cases}
\end{equation}
where, in the second case, $C$ is the unique bipartite component and the product runs over the remaining components $C'$ of $G$. For an isolated vertex we take $\tau(C)=1$. In particular, if $G$ is connected and bipartite, then $\adj(Q)=\tau(G)\,zz^T$.

The following quantities are used throughout:
\[
t=Q^{\dagger}\one,\qquad \theta=\one^TQ^{\dagger}\one, \qquad \gamma=4m\theta-(n-4)^2 .
\]

\begin{lemma}\label{lem:CSgen}
    Let $M$ be a real positive semidefinite matrix and $x\in \mathrm{range}\,M$. Then $(x^Tx)^2\le (x^TMx)(x^TM^{\dagger}x)$, with equality if and only if $Mx=cx$ for some scalar $c$.
\end{lemma}

This is the Cauchy--Schwarz inequality applied to $M^{1/2}x$ and $(M^{\dagger})^{1/2}x$, whose inner product is $x^TMM^{\dagger}x=x^Tx$; it is the elementary half of the Kantorovich inequality. The graph structure enters only in the following special case.

\begin{lemma}\label{lem:CS}
    Let $G$ be a graph in which every bipartite component is balanced, i.e.\ $\one\perp\ker Q$. Then 
    \[
    4m\theta\ge n^2,
    \]
    with equality if and only if $G$ is regular. Consequently, if $n\ge 3$, then $\gamma\ge 8(n-2)>0$.
\end{lemma}

\begin{proof}
    The hypothesis says $\one\in\mathrm{range}\,Q$. Apply Lemma~\ref{lem:CSgen} with $M=Q$ and $x=\one$. Then $x^Tx=n$ and $\one^TQ\one=2\one^Td=4m$. Equality holds if and only if $Q\one=2d$ is a multiple of $\one$, i.e.\ $G$ is regular. Finally, $\gamma\ge n^2-(n-4)^2=8(n-2)$.
\end{proof}

The next lemma records the sign pattern of the spectrum of $H(G)$ and its consequence for the Hamming energy $HE(G)=\displaystyle\sum_i|\lambda_i|$, both due to Ramane et al.~\cite{RMPP26}.

\begin{lemma}[{\cite[Thm.~3.1, Cor.~3.1]{RMPP26}}]\label{lem:HE}
    Let $G$ be a graph that is neither edgeless nor $K_2$, and let $\lambda_1\ge\cdots\ge\lambda_n$ be the eigenvalues of $H(G)$. Then $\lambda_1>0\ge \lambda_2$. Consequently 
    \[
    HE(G)=2\lambda_1=2\rho\bigl(H(G)\bigr).
    \]
\end{lemma}

\section{Main Results}\label{sec-3}
\subsection{Determinant, singularity and inertia}
\begin{theorem}\label{thm:det}
    For every graph $G$ on $n$ vertices with $m$ edges and every real $x$,
    \[
    \det\bigl(H(G)+xJ\bigr)=(-2)^{n-4}\bigl[(n-4)^2\det Q-(4m+8x)\,\one^{T} \adj(Q)\one\bigr].
    \]
    In particular,
    \[
    \det H(G)=(-2)^{n-4}\bigl[(n-4)^2\det Q-4m\, \one^{T}\adj(Q)\one\bigr],
    \]
    and the sum of all cofactors of $H(G)$ is 
    \[
    \mathrm{cof}\,H(G):=\one^{T}\adj\bigl(H(G)\bigr)\one=(-2)^{n-1}\, \one^{T}\adj(Q)\one .
    \]
    Consequently $\det H(G)=(-2)^{n-4}(n-4)^2\det Q+\frac{m}{2}\, \mathrm{cof}\,H(G)$.
\end{theorem}

\begin{proof}
    We prove more generally: \emph{for any real symmetric $n\times n$ matrix $Q$, with $d:=\frac{1}{2}Q\one$, $\mu:=\frac{1}{2}\one^{T}d$ and $\mathcal{K}:=d\one^{T}+\one d^{T}-2Q$,}
    \begin{equation}\label{eq:abstract}
    \det(\mathcal{K}+xJ)=(-2)^{n-4}\bigl[(n-4)^2\det Q-(4\mu+ 8x)\, \one^{T}\adj(Q)\one\bigr].     
    \end{equation}
    For the signless Laplacian, $Q=\mathrm{Deg}+A$, we have $\frac{1}{2}Q\one=d$, $\mu=m$ and $\mathcal{K}=H(G)$ (Lemma~\ref{lem:H}), so \eqref{eq:abstract} gives the first formula; $x=0$ gives the second. For any square matrix $M$, $\det(M+xJ)=\det M+x\,\one^{T}\adj(M)\one$, so comparing the coefficients of $x$ gives $\mathrm{cof}\,H(G)=-8(-2)^{n-4}\one^{T}\adj(Q)\one$, and the last relation follows. The extra generality is needed because the argument below perturbs $Q$ to $Q+yI$, which is no longer the signless Laplacian of a graph.

    First let $Q$ be invertible, put $\sigma=\one^{T}Q^{-1}\one$ and $u=d+\frac{x}{2}\one$, so that $\mathcal{K}+xJ=-2Q+UV^{T}$ with $U=[\,u\ \ \one\,]$ and $V=[\, \one\ \ u\,]$. Since $Q^{-1}d=\frac{1}{2}\one$ and $\one^{T}d=2\mu$, we have $\one^{T}Q^{-1}u=\frac{n}{2}+\frac{x\sigma}{2}=: \nu$ and $u^{T}Q^{-1}u=\mu+\frac{xn}{2}+ \frac{x^2\sigma}{4}=:\eta$. Then 
    \[
    I_2+V^{T}(-2Q)^{-1}U=\begin{pmatrix}
        1-\frac{\nu}{2}&-\frac{\sigma}{2}\\
        -\frac{\eta}{2}&1-\frac{\nu}{2}
    \end{pmatrix},
    \]
    whose determinant is $\bigl(1-\frac{\nu}{2}\bigr)^2-\frac{\sigma\eta}{4}=\frac{1}{16}\bigl[(n-4)^2-4\mu\sigma-8x\sigma\bigr]$; the terms in $x^2$ cancel. By the matrix determinant lemma~\cite{HJ13}, $\det(\mathcal{K}+xJ)=(-2)^n\det Q\cdot\frac{1}{16}\bigl[(n-4)^2-4\mu\sigma-8x\sigma\bigr]$, which is \eqref{eq:abstract} because $\sigma\det Q=\one^{T}\adj(Q)\one$.

    For general symmetric $Q$, apply this to $Q+yI$. Both sides of \eqref{eq:abstract} are then polynomials in $y$ that agree for all but finitely many $y$. Hence they agree identically, in particular at $y=0$.
\end{proof}

\begin{corollary}\label{cor:detall}
    Let $G$ be a graph on $n$ vertices with $m\geq1$ edges and $b$ bipartite components.
    \begin{enumerate}
        \item[(a)] If $b=0$, then $\det H(G)=(-1)^{n-1}2^{n-4}\, \gamma\, \det Q\neq 0$, with $\gamma=4m\, \one^{T}Q^{-1}\one-(n-4)^2\ge 8(n-2)$. If $G$ is moreover $r$-regular, then $\det H(G)=(-2)^{n-1}(n-2)\det Q=(-2)^{n-1}(n-2)\displaystyle\prod_{i=1}^{n}(r+\lambda_i)$ where $\lambda_1,\dots, \lambda_n$ are the adjacency eigenvalues. 
    \item[(b)] If $b=1$ and $C$ is the bipartite component, then 
    \[
    \det H(G)=(-1)^{n-1}2^{n-2}\,m\, \tau(C)\,k_C^{2}\prod_{C'\neq C}\det Q(C').
    \]
    \item[(c)] If $b\ge 2$, then $\det H(G)=0.$ 
     \end{enumerate}
\end{corollary}
\begin{proof}
    (a) Here $Q$ is positive definite, $\adj(Q)=\det(Q)Q^{-1}$, and Theorem~\ref{thm:det} gives $\det H=(-2)^{n-4}\det Q\, (-\gamma)$. Every component has an odd cycle, so $n\ge3$ and $\gamma\ge8(n-2)>0$ by Lemma~\ref{lem:CS}. For regular $G$ equality holds there, and $Q=rI+A$. (b) and (c) follow from Theorem~\ref{thm:det}, $\det Q=0$ and \eqref{eq:adjQ}, since $\one^{T}z_C=k_C$.
\end{proof}

\begin{corollary}\label{cor:bip}
If $G$ is connected and bipartite on $n\ge 2$ vertices, then 
\[
\det H(G)=(-1)^{n-1}2^{n-2}\,m\, \tau(G)\, (|X|-|Y|)^2.
\]
In particular, for a tree $T$ on $n\ge2$ vertices, $\det H(T)=(-1)^{n-1}(n-1)2^{n-2}(|X|-|Y|)^2$.
\end{corollary}

\begin{proof}
    Corollary~\ref{cor:detall}(b) with $C=G$. For a tree, $m=n-1$ and $\tau=1$.
\end{proof}

Thus $|\det H(T)|$ depends only on $n$ and $|X|-|Y|$: among trees on $n$ vertices it is largest for the star $K_{1,n-1}$ and vanishes exactly for the balanced trees.

\begin{corollary}\label{cor:cof}
    Let $G$ be a graph on $n$ vertices with $m\ge1$ edges and $b$ bipartite components.
    \begin{enumerate}
        \item[(a)] If $b=0$, then $\mathrm{cof}\,H(G)=(-2)^{n-1}\, \theta\det Q$, which is nonzero with sign $(-1)^{n-1}$.
        \item[(b)] If $b=1$ and $C$ is the bipartite component, then $\mathrm{cof}\,H(G)=(-2)^{n-1}\, \tau(C)\,k_C^2\displaystyle\prod_{C'\neq C}\det Q(C')$.
        \item[(c)] If $b\ge2$, then $\mathrm{cof}\,H(G)=0.$ 
    \end{enumerate}
    In particular, for a connected bipartite graph $\det H(G)=\frac{m}{2}\, \mathrm{cof}\,H(G)$, and for a tree $T$,
    \[
    \mathrm{cof}\,H(T)=(-1)^{n-1}2^{n-1}(|X|-|Y|)^2, \qquad \det H(T)=\frac{n-1}{2}\, \mathrm{cof}\,H(T).
    \]
\end{corollary}

\begin{proof}
    Combine Theorem~\ref{thm:det} with $\adj(Q)=\det(Q)Q^{-1}$ when $b=0$, and with \eqref{eq:adjQ} otherwise.
\end{proof}

\begin{remark}
    For the distance matrix of a tree, Graham and Pollak's determinant and the cofactor sum $\mathrm{cof}\, D(T)=(-1)^{n-1}2^{n-2}$ satisfy $\det D(T)=(n-1)\, \mathrm{cof}\,D(T)$~\cite{GP71,Bap14}; Corollary~\ref{cor:cof} is the Hamming analogue. When $H(G)$ is invertible, $\one^{T}H(G)^{-1}\one=\mathrm{cof}\,H(G)/\det H(G)$; for $b=0$ this equals $8\theta/\gamma$, as one also reads off from Theorem~\ref{thm:mp}. In the singular case (c) of Corollary~\ref{cor:detall}, and also when the single bipartite component is balanced, $\det(H(G)+xJ)$ vanishes identically, since $\ker H(G)\cap\one^{\perp}\neq\{0\}.$
\end{remark}

\begin{corollary}\label{cor:sing}
   Let $G$ be a graph on $n\ge3$ vertices with $m\ge1$ edges and $b$ bipartite components.
   \begin{enumerate}
       \item[(a)] If every bipartite component is balanced (in particular if $b=0$), then $\ker H(G)=\ker Q$ and $\In H(G)=(1,\,n-1-b,\,b)$.
       \item[(b)] Otherwise, $\ker H(G)=\ker Q\cap\one^{\perp}$ and $\In H(G)=(1,\,n-b,\,b-1)$. 
   \end{enumerate}
   Hence $H(G)$ is singular if and only if $b\ge2$, or $b=1$ and the bipartite component is balanced. 
\end{corollary}

\begin{proof}
    Write $K=\ker Q$. Let $Hx=0$ with $H=H(G)$, and put $\alpha=\one^Tx$ and $\beta=d^Tx$. By Lemma~\ref{lem:H}, $2Qx=\alpha d+\beta\one$.

    In case (b), $\one\notin\mathrm{range}\,Q$ while $d=\frac{1}{2}Q\one\in\mathrm{range}\,Q$, so $\beta=0$. Then $Q(x-\frac{\alpha}{4}\one)=0$, so $x=\frac{\alpha}{4}\one+w$ with $w\in K$. Since $d^Tw=0$, we get $0=\beta=\frac{\alpha}{4}\cdot2m$, so $\alpha=0$, and then $\one^Tw=\alpha=0$. Conversely every $w\in K\cap\one^{\perp}$ satisfies $Hw=d(\one^Tw)+\one(d^{T}w)-2Qw=0$. So $\ker H=K\cap\one^{\perp}$, which has dimension $b-1$ because $\one^T$ does not vanish on $K$.

    In case (a), $\one=\Pi\one$ and $Qt=\one$, so $x=\frac{\alpha}{4}\one+\frac{\beta}{2}t+w$ with $w\in K$. Using $\one^Tw=d^Tw=0$, $\one^Tt=\theta$ and $d^Tt=\frac{1}{2}\one^T\Pi\one=\frac{n}{2}$, we get 
    \[
    \alpha=\tfrac{n}{4}\alpha+\tfrac{\theta}{2}\beta,\qquad \beta=\tfrac{m}{2}\alpha+\tfrac{n}{4}\beta.
    \]
    This homogeneous system has determinant $\frac{(n-4)^2-4m\theta}{16}=-\frac{\gamma}{16}\neq0$ by Lemma~\ref{lem:CS}, so $\alpha=\beta=0$ and $x\in K$. Conversely $Hw=0$ for $w\in K$. So $\ker H=K$, of dimension $b$.

    For the inertia, $G$ is neither edgeless  nor $K_2$, so $n_+=1$ by Lemma~\ref{lem:HE}. Since $n_0=\dim \ker H$, we get $n_-=n-1-\dim \ker H$.
\end{proof}

\begin{remark}
    For connected $G$ on $n\ge3$ vertices we have $b\le1$, and Corollary~\ref{cor:sing} says: $H(G)$ is singular if and only if $G$ is bipartite and balanced, and $\In H(G)=(1,n-2,1)$ in that case and $\In H(G)=(1,n-1,0)$ otherwise.
\end{remark}
\begin{remark}
    The count $n_+=1$ was obtained by Ramane et al.~\cite{RMPP26} using a proposition of Bapat and Raghavan. It is also an instance of the classical fact that a nonzero EDM has exactly one positive eigenvalue~\cite{Gow85,Sch35}. The new information in Corollary~\ref{cor:sing} is the nullity, for every graph. The hypotheses $n\ge3$ and $m\ge1$ exclude only $K_2$ and the edgeless graphs, for which $H=0$.
\end{remark}

\begin{example}\label{ex:det}
    $\det H(P_n)=(n-1)2^{n-2}$ for odd $n$ and $0$ for even $n$. Also $\det H(K_{1,n-1})=(-1)^{n-1}(n-1)(n-2)^22^{n-2}$ and $\det H(K_{p,q})=(-1)^{p+q-1}2^{p+q-2}p^qq^p(p-q)^2$. For complete graphs, $\det H(K_n)=(-1)^{n-1}2^n(n-1)(n-2)^n$. Finally, $\det H(C_n)=2^{n+1}(n-2)$ for odd $n$ and $0$ for even $n$. The last two follow from Corollary~\ref{cor:detall}(a), using $\det Q(K_n)=2(n-1)(n-2)^{n-1}$ and $\det Q(C_{2\ell+1})=4$. For a disconnected example, adding an isolated vertex to a graph $G_0$ without bipartite components gives, by Corollary~\ref{cor:detall}(b), $\det H(G_0\cup K_1)=(-1)^{n-1}2^{n-2}m\det Q(G_0)\neq 0$.
\end{example}

\subsection{The inverse when every bipartite component is balanced}\label{sec:mp}

When every bipartite component is balanced (in particular when $G$ has none), $\one\perp\ker Q$, and $H(G)$ admits one closed form.

\begin{theorem}\label{thm:mp}
    Let $G$ be a graph on $n\ge3$ vertices in which every bipartite component is balanced. Then
    \[
    H(G)^{\dagger}=-\frac{1}{2}\,Q^{\dagger}+\frac{1}{2\gamma}\Bigl[\theta J+(4-n)\bigl(\one t^T+t\one^T\bigr)+4m\,tt^T\Bigr],
    \]
    where $t=Q^{\dagger}\one$, $\theta=\one^TQ^{\dagger}\one$ and $\gamma=4m\theta-(n-4)^2\ge8(n-2)$.
\end{theorem}

\begin{proof}
 By hypothesis $\Pi\one=\one$. Since $d=\frac{1}{2}Q\one$, we get $Q^{\dagger}d=\frac{1}{2}\Pi\one=\frac{1}{2}\one$. Hence $d^Tt=\frac{n}{2}$, and also $\one^Tt=\theta$ and $Qt=\Pi\one=\one$. Write $H=H(G)=d\one^T+\one d^T-2Q$.

 \emph{Action of $H$.} By Lemma~\ref{lem:H} and the facts above,
 \[
 H\one=(n-4)\,d+2m\, \one,\qquad Ht=\theta\,d+\tfrac{n-4}{2}\, \one,
 \]
 so that $H[\, \one\ \ t\,]=[\,d\ \ \one\,]\,\Psi$ with 
 \[
 \Psi=\begin{bmatrix}n-4 & \theta\\
 2m& \frac{n-4}{2}     
 \end{bmatrix}.
 \]
Moreover, using $Q^{\dagger}\one=t$ and $Q^{\dagger}d=\frac{1}{2}\one$,
\[
H\bigl(-\tfrac{1}{2}Q^{\dagger}\bigr)=-\tfrac{1}{2}\,d\,t^T-\tfrac{1}{4}\, \one\one^T+\Pi.
\]

\emph{The candidate.} Put
\[
F=\frac{1}{\gamma}\begin{bmatrix}
    \frac{\theta}{2}& \frac{4-n}{2}\\
    \frac{4-n}{2}& 2m
\end{bmatrix}, \qquad X=-\tfrac{1}{2}Q^{\dagger}+[\, \one\ \ t\,]\,F\,[\, \one\ \ t\,]^T.
\]
Expanding the product shows that $X$ is the matrix in the statement. A direct multiplication gives 
\[
\Psi F=\frac{1}{\gamma}\begin{bmatrix}
    0& \frac{4m\theta-(n-4)^2}{2}\\
    \frac{4m\theta-(n-4)^2}{4} &0
\end{bmatrix}=\begin{bmatrix}
    0&\frac{1}{2}\\
    \frac{1}{4} &0
\end{bmatrix}.
\]
Therefore
\[
HX=\Pi-\tfrac{1}{2}\,dt^T-\tfrac{1}{4}\, \one\one^T+[\,d\ \ \one\,]\begin{bmatrix}
    0& \frac{1}{2}\\
    \frac{1}{4}& 0
\end{bmatrix}[\, \one\ \ t\,]^T=\Pi.
\]

\emph{Penrose equations.} $X$ is symmetric. If $b=0$, then $HX=\Pi=I$ and we are done. In general, $X$ annihilates $\ker Q$: for $w\in\ker Q$ we have $Q^{\dagger}w=0$, $\one^Tw=0$ and $t^Tw=\one^TQ^{\dagger}w=0$. Hence $X\Pi=\Pi X=X$.
Also $Hw=0$ for $w\in \ker Q$
(Corollary~\ref{cor:sing}), so $H\Pi=\Pi H=H$. Now $HX=\Pi$ and $XH=(HX)^T=\Pi$ are symmetric, $HXH=\Pi H=H$, and $XHX=X\Pi=X$. Thus $X=H^{\dagger}$. Finally, $\gamma\ge8(n-2)>0$ by Lemma~\ref{lem:CS}.
\end{proof}

\begin{corollary}\label{cor:nobip}
    Let $G$ be a graph on $n\ge3$ vertices with no bipartite component. Then $H(G)$ is invertible and
    \[
    H(G)^{-1}=-\frac{1}{2}\,Q^{-1}+\frac{1}{2\gamma}\Bigl[\theta J+(4-n)\bigl(\one t^{T}+t\one^T\bigr)+4m\, tt^T\Bigr],
    \]
    where
    $t=Q^{-1}\one$, $\theta=\one^TQ^{-1}\one$ and $\gamma=4m\theta-(n-4)^2\ge8(n-2)$.
\end{corollary}
\begin{proof}
    Here $\ker Q=\{0\}$ by Lemma~\ref{lem:Q}, so $Q^{\dagger}=Q^{-1}$, and $\ker H(G)=\ker Q=\{0\}$ by Corollary~\ref{cor:sing}; hence $H(G)^{\dagger}=H(G)^{-1}$. Theorem~\ref{thm:mp} applies, since its hypothesis that every bipartite component is balanced holds trivially when there are none.
\end{proof}

\begin{remark}
    The correction term is $[\, \one\ \ t\,]\, F\,[\, \one\ \ t\,]^T$, and $\det F=\frac{1}{4\gamma}>0$. So $H(G)^{\dagger}+\frac{1}{2}Q^{\dagger}$ is positive semidefinite of rank at most two, supported on $\mathrm{span}\{\one,Q^{\dagger}\one\}$. This is the Hamming counterpart of the Graham--Lov\'asz description of $D(T)^{-1}$ as $-\frac{1}{2}$ the Laplacian plus a rank-one matrix~\cite{GL78}.
\end{remark}

\begin{corollary}\label{cor:reg}
    For every $r$-regular graph $G$ with $r\ge1$ on $n\ge3$ vertices, connected or not,
    \[
    H(G)^{\dagger}=-\frac{1}{2}\,Q^{\dagger}+\frac{1}{4r(n-2)}\,J.
    \]
    In particular, $H(K_n)^{-1}=-\frac{1}{2(n-2)}I+\frac{1}{2(n-1)(n-2)}J$ for $n\ge3$.
\end{corollary}

\begin{proof}
    Every bipartite component of a regular graph is regular, hence balanced, so Theorem~\ref{thm:mp} applies. Since $Q\one=2r\one$ and $\one\perp\ker Q$, we have $t=\frac{1}{2r}\one$, $\theta=\frac{n}{2r}$, $m=\frac{nr}{2}$ and $\gamma=8(n-2)$. The bracket equals $\bigl[\frac{n}{2r}+\frac{4-n}{r}+\frac{n}{2r}\bigr]J=\frac{4}{r}J$. For $K_n$, use $Q^{-1}=\frac{1}{n-2}\bigl(I-\frac{1}{2(n-1)}J\bigr)$. 
\end{proof}

\subsection{The inverse when some bipartite component is unbalanced}\label{sec:unbal}

If some bipartite component is unbalanced (for instance, if $G$ has an isolated vertex), then $\one\notin\mathrm{range}\, Q$ and the computation of Theorem~\ref{thm:mp} breaks down. The projection $\hat z$ of $\one$ onto $\ker Q$ then enters the formula; recall that $\kappa=\one^T\hat z=\hat z^T\hat z=\displaystyle\sum_C k_C^2/n_C>0$.

\begin{theorem}\label{thm:unbal}
    Let $G$ be a graph with $m\ge1$ edges having at least one unbalanced bipartite component. Then 
    \[
    H(G)^{\dagger}=-\frac{1}{2}\,Q^{\dagger}+\frac{1}{8m}\,vv^T-\frac{\theta}{2\kappa^2}\, \hat z\hat z^T+\frac{1}{2\kappa}\bigl(\hat zt^T+t\hat z^T\bigr),
    \]
    where $v=\one+\frac{4-n}{\kappa}\, \hat z$,
    $t=Q^{\dagger}\one$ and 
    $\theta=\one^TQ^{\dagger}\one$. If $b=1$, then $H(G)$ is invertible and this is $H(G)^{-1}$.
\end{theorem}

\begin{proof}
    By Lemma~\ref{lem:Q} and the consequences listed after it, $Q\hat z=0$, $d^T\hat z=0$, $t^T\hat z=0$ and $\Pi\one=\one-\hat z$. Hence
    \[
    Q^{\dagger}d=\tfrac{1}{2}\Pi\one=\tfrac{1}{2}(\one-\hat z),\qquad Qt=\one-\hat z,\qquad d^Tt=\tfrac{1}{2}(n-\kappa).
    \]
    Put $W=[\,\hat z\ \ \one\ \ t\,]$ and $Z=[\,d\ \ \one\ \ \hat z\,]$. A direct computation gives
    \[
    H\hat z=\kappa\,d,\qquad H\one=(n-4)d+2m\one,\qquad Ht=\theta\,d+c\,\one+2\hat z,\qquad c=\tfrac{n-\kappa}{2}-2,
    \]
    that is, $HW=Z\Phi$ with 
    \[
    \Phi=\begin{bmatrix}
        \kappa&n-4&\theta\\
        0&2m&c\\
        0&0&2
    \end{bmatrix}.
    \]
    Similarly,
    \[
    H\bigl(-\tfrac{1}{2}Q^{\dagger}\bigr)=\Pi-\tfrac{1}{2}\,dt^T-\tfrac{1}{4}\,\one(\one-\hat z)^T=\Pi'-ZRW^T,\qquad R=\begin{bmatrix}
        0&0&\frac{1}{2}\\
        -\frac{1}{4}&\frac{1}{4}&0\\
    \frac{1}{\kappa}&0&0
    \end{bmatrix},
    \]
    where $\Pi'=\Pi+\frac{1}{\kappa}\hat z\hat z^T$, the rows of $R$ correspond to $d,\one,\hat z$ and its columns to $\hat z,\one,t$. Since $\hat z/\sqrt{\kappa}$ is a unit vector in $\ker Q$, $\Pi'$ is the orthogonal projection onto the orthogonal complement of $K_0:=\ker Q\cap\hat z^{\perp}=\ker Q\cap\one^{\perp}$.

    Let 
    \[
    \mathcal{A}=\begin{bmatrix}
        \frac{(n-4)^2-4m\theta}{8\kappa^2m}&\frac{4-n}{8\kappa m}&\frac{1}{2\kappa}\\
        \frac{4-n}{8\kappa m}&\frac{1}{8m}&0\\
        \frac{1}{2\kappa}&0&0
    \end{bmatrix}.
    \]
    We check $\Phi\mathcal{A}=R$ row by row, writing $a_i$ for the $i$-th row of $\mathcal{A}$. The third row is $2a_3=(\frac{1}{\kappa},0,0)$. The second row is $2m\,a_2+c\,a_3=\bigl(\frac{4-n+2c}{4\kappa},\frac{1}{4},0\bigr)=\bigl(-\frac{1}{4},\frac{1}{4},0\bigr)$. For the first row, $\kappa\,a_1+(n-4)a_2+\theta a_3$ has entries 
    \[
    \frac{(n-4)^2-4m\theta}{8\kappa m}-\frac{(n-4)^2}{8\kappa m}+\frac{\theta}{2\kappa}=0, \qquad \frac{4-n}{8m}+\frac{n-4}{8m}=0, \qquad \frac{1}{2}.
    \]
Put $X=-\frac{1}{2}Q^{\dagger}+W\mathcal{A}W^T$. Then 
\[
HX=\Pi'-ZRW^T+Z\Phi\mathcal{A}W^T=\Pi'  .
\]
$X$ is symmetric and annihilates $K_0$, since $Q^{\dagger}w=0$ and $\hat z^Tw=\one^Tw=t^Tw=0$ for $w\in K_0$; also $Hw=0$ for $w\in K_0$ (Corollary~\ref{cor:sing}). As in the proof of Theorem~\ref{thm:mp}, the four Penrose equations follow, so $X=H^{\dagger}$. If $b=1$, then $K_0=\{0\}$, $\Pi'=I$ and $X=H^{-1}$. Expanding $W\mathcal{A}W^T$, and using 
\[
vv^T=J+\tfrac{4-n}{\kappa}\bigl(\one\hat z^T+\hat z\one^T\bigr)+\tfrac{(n-4)^2}{\kappa^2}\hat z\hat z^T,
\]
gives the stated form.  
\end{proof}

\begin{corollary}\label{cor:unbalconn}
    Let $G$ be a connected bipartite graph on $n\ge2$ vertices with $k=|X|-|Y|\neq 0$. Then $H(G)$ is invertible and 
    \[
    H(G)^{-1}=-\frac{1}{2}\, Q^{\dagger}+\frac{1}{8m}\,vv^T-\frac{\theta}{2k^2}\,zz^T+\frac{1}{2k}\bigl(zt^T+tz^T\bigr),\qquad v=\one+\frac{4-n}{k}\,z .
    \]
\end{corollary}

\begin{proof}
    Here $\hat z=\frac{k}{n}z$ and $\kappa=\frac{k^2}{n}$, so $\frac{1}{\kappa}\hat z=\frac{1}{k}z$; substitute into Theorem~\ref{thm:unbal}.
\end{proof}
\subsection{Trees}\label{sec:trees}

For a tree $T$ with distance matrix $D(T)$ we have $L^{\dagger}=-\frac{1
}{2}PD(T)P$, since resistance distance equals ordinary distance in a tree~\cite{KR93, Bap14}.
Combined with $Q^{\dagger}=SL^{\dagger}S$ (Section~2), every quantity in Theorem~\ref{thm:mp} and Corollary~\ref{cor:unbalconn} becomes explicit in terms of $D(T)$.

\begin{corollary}\label{cor:tree}
    Let $T$ be a tree on $n\ge3$ vertices with bipartition $(X,Y)$, $k=|X|-|Y|$, $D=D(T)$ and $w=Pz=z-\frac{k}{n}\one$. Then 
    \[
    Q^{\dagger}=-\tfrac{1}{2}\,SPDPS,\qquad t=-\tfrac{1}{2}\,SPDw,\qquad \theta=-\tfrac{1}{2}\,w^{T}Dw,\qquad m=n-1.
    \]
    If $k\neq 0$, then $H(T)^{-1}$ is given by Corollary~\ref{cor:unbalconn} with these values. If $k=0$, then $w=z$, $H(T)^{\dagger}$ is given by Theorem~\ref{thm:mp}, and Lemma~\ref{lem:CS} yields the distance inequality 
    \[
    -2(n-1)\,z^TD(T)\,z\ \ge\ n^2 ,
    \]
     which is strict for every balanced tree with $n\ge 4$.
\end{corollary}
     \begin{proof}
         We have $t=SL^{\dagger}S\one=SL^{\dagger}z=-\frac{1}{2}SPDPz$ and $\theta=z^{T}L^{\dagger}z=-\frac{1}{2}(Pz)^TD(Pz)$. The inequality is $4m\theta\ge n^2$ with $m=n-1$. It is strict because a tree on $n\ge 3$ vertices is not regular.
     \end{proof}

\section{Conclusion}

We have studied the Hamming matrix $H(G)$ of a graph through the identity $H(G)=d\one^T+\one d^T-2Q$, which presents it as a Euclidean distance matrix whose Gram matrix is the signless Laplacian. This viewpoint turns questions about $H(G)$ into questions about $Q$, and the combinatorics of the graph enters through the kernel of $Q$, that is, through the bipartite components of $G$ and their part sizes.

For every graph we obtained $\det(H(G)+xJ)$ as an explicit polynomial in $x$, and hence both the determinant and the sum of cofactors of $H(G)$. For a connected bipartite graph the determinant is $(-1)^{n-1}2^{n-2}m\,\tau(G)(|X|-|Y|)^2$, and for a tree it is $(-1)^{n-1}(n-1)2^{n-2}(|X|-|Y|)^2$, a Hamming analogue of the Graham--Pollak theorem; the cofactor sum satisfies the companion relation $\det H(T)=\frac{n-1}{2}\,\mathrm{cof}\,H(T)$. We determined the kernel, and hence the nullity and inertia, of $H(G)$ for every graph in terms of its bipartite components. In particular, the Hamming matrix of a connected graph on at least two vertices is singular exactly when the graph is bipartite with parts of equal size.

Finally, we gave the Moore--Penrose inverse of $H(G)$, which is the inverse whenever it exists, for every graph with at least three vertices and one edge. When every bipartite component is balanced, and in particular when there is none, $H(G)^{\dagger}$ is $-\frac{1}{2}Q^{\dagger}$ plus a positive semidefinite correction of rank at most two supported on $\mathrm{span}\{\one,Q^{\dagger}\one\}$, in the spirit of the Graham--Lov\'asz description of the inverse of the distance matrix of a tree. Otherwise the projection of $\one$ onto $\ker Q$ enters the formula, which then has a genuinely different shape. Both formulas are explicit in terms of $Q^{\dagger}$. The first reduces to $-\frac{1}{2}Q^{\dagger}+\frac{1}{4r(n-2)}J$ for every $r$-regular graph, and for trees they are expressed through the distance matrix.

Together these results settle the classical questions of determinant, singularity and inverse for the Hamming matrix, complementing the existing work on its eigenvalues and energy.


\end{document}